# Dislocated generalized Branciari metric spaces and fixed point theorems

**Jawad Ettayb**

Independent researcher, Had Soualem, Morocco
E-mail: jawad.ettayb@gmail.com

**Summary.** In this paper, we introduce dislocated generalized Branciari metric spaces and prove the Banach fixed point theorem in complete dislocated generalized Branciari metric spaces. On the other hand, we introduce dislocated quasi-generalized Branciari metric spaces and quasi-generalized Branciari metric spaces and obtain the Banach fixed point theorem in complete dislocated quasi-generalized Branciari metric spaces and complete quasi-generalized Branciari metric spaces.

## 1 INTRODUCTION

The Banach contraction principle is one of the fundamental results in nonlinear analysis and fixed point theory. Since its introduction, this principle has inspired numerous generalizations through the modification of the underlying metric structure and the weakening of the contractive conditions. These developments have played an important role in extending fixed point theory to broader mathematical settings.

In this direction, Hitzler and Seda [1] introduced the concept of dislocated metric spaces, in which the self-distance of a point is not necessarily zero. This framework provided a new perspective on metric structures and opened the door to further investigations of fixed point results in generalized spaces. Subsequently, Zeyada et al. [2] extended this approach by introducing dislocated quasi-metric spaces, where symmetry is no longer required, thereby providing a more flexible framework for studying fixed point problems.

Another important development was initiated by Branciari [4], who established a Banach–Caccioppoli-type fixed point theorem in a class of generalized metric spaces. His approach replaced the classical triangle inequality with a four-point inequality, offering a significant generalization of the conventional metric framework. This contribution stimulated considerable interest in the study of fixed point theory under generalized distance structures.

More recently, Kostić [3] investigated generalized Branciari metrics, establishing new fixed point results and discussing several open problems. Such developments demonstrate the continuing importance of generalized metric structures in nonlinear analysis and highlight the potential for further extensions of classical fixed point principles.

Motivated by these contributions, the present work aims to introduce dislocated generalized Branciari metric spaces, dislocated quasi-generalized Branciari metric spaces and quasi-generalized Branciari metric spaces and to prove some results on fixed point theorems for some self-mappings in complete dislocated generalized Branciari metric spaces, complete dislocated quasi-generalized Branciari metric spaces and complete quasi-generalized Branciari metric spaces.

## 2 MAIN RESULTS

We present our main results.

**Definition 1.** Let $X$ be a non-empty set and let $d: X \times X \to \mathbb{R}_+$ be a mapping such that

(i) If $d(x, y) = 0$, then $x = y$;

(ii) For all $x, y \in X$, $d(x, y) = d(y, x)$;

(iii) For all $x, y \in X$, and all distinct points $u, v \in X \setminus \{x, y\}$,

$$d(x, y) \leq d(x, u) + d(u, v) + d(v, y) + d(x, v) + d(y, u).$$

Then $d$ is called a dislocated generalized Branciari metric (d.g.B.m. for short) on $X$, and $(X, d)$ is called a dislocated generalized Branciari metric space (d.g.B.m.s. in short).

**Definition 2.** Let $X$ be a dislocated generalized Branciari metric space. A sequence $\{x_n\}$ in $X$ is said to be a Cauchy sequence if

$$\lim_{n,m \to \infty} d(x_n, x_m) = 0.$$

**Definition 3.** Let $X$ be a dislocated generalized Branciari metric space. A sequence $\{x_n\}$ in $X$ converges in $X$ if there exists an element $x \in X$ such that

$$\lim_{n \to \infty} d(x_n, x) = 0.$$

If $\{x_n\}$ converges to $x$, we write $x_n \to x$ as $n \to \infty$. A dislocated generalized Branciari metric space in which every Cauchy sequence converges will be called complete.

Now, we introduce the dislocated quasi-generalized Branciari metric space as follows:

**Definition 4.** Let $X$ be a non-empty set and let $d: X \times X \to \mathbb{R}_+$ be a mapping such that

(i) If $d(x, y) = d(y, x) = 0$, then $x = y$;

(ii) For all $x, y \in X$, and all distinct points $u, v \in X \setminus \{x, y\}$,

$$d(x, y) \leq d(x, u) + d(u, v) + d(v, y) + d(x, v) + d(y, u).$$

Then $d$ is called a dislocated quasi-generalized Branciari metric (dq.g.B.m. for short) on $X$, and $(X, d)$ is called a dislocated quasi-generalized Branciari metric space (dq.g.B.m.s. in short).

**Definition 5.** Let $X$ be a dislocated quasi-generalized Branciari metric space. A sequence $\{x_n\}$ in $X$ is said to be a Cauchy sequence if

$$\lim_{m,n \to \infty} d(x_n, x_m) = \lim_{m,n \to \infty} d(x_m, x_n) = 0.$$

**Definition 6.** Let $X$ be a dislocated quasi-generalized Branciari metric space. A sequence $\{x_n\}$ in $X$ converges in $X$ if there exists an element $x \in X$ such that

$$\lim_{n \to \infty} d(x_n, x) = \lim_{n \to \infty} d(x, x_n) = 0.$$

If $\{x_n\}$ converges to $x$, we write $x_n \to x$ as $n \to \infty$. A dislocated quasi-generalized Branciari metric space in which every Cauchy sequence converges will be called complete.

Now, we introduce the quasi-generalized Branciari metric space as follows:

**Definition 7.** Let $X$ be a non-empty set and let $d: X \times X \to \mathbb{R}_+$ be a mapping such that

(i) $d(x, y) = d(y, x) = 0$ if and only if $x = y$;

(ii) For all $x, y \in X$, and all distinct points $u, v \in X \setminus \{x, y\}$,

$$d(x, y) \leq d(x, u) + d(u, v) + d(v, y) + d(x, v) + d(y, u).$$

Then $d$ is called a quasi-generalized Branciari metric (q.g.B.m. for short) on $X$, and $(X, d)$ is called a quasi-generalized Branciari metric space (q.g.B.m.s. in short).

**Definition 8.** Let $X$ be a quasi-generalized Branciari metric space. A sequence $\{x_n\}$ in $X$ is said to be a Cauchy sequence if

$$\lim_{m,n \to \infty} d(x_n, x_m) = \lim_{m,n \to \infty} d(x_m, x_n) = 0.$$

**Definition 9.** Let $X$ be a quasi-generalized Branciari metric space. A sequence $\{x_n\}$ in $X$ converges in $X$ if there exists an element $x \in X$ such that

$$\lim_{n \to \infty} d(x_n, x) = \lim_{n \to \infty} d(x, x_n) = 0.$$

If $\{x_n\}$ converges to $x$, we write $x_n \to x$ as $n \to \infty$. A quasi-generalized Branciari metric space in which every Cauchy sequence converges will be called complete.

**Lemma 1.** Let $X$ be a dislocated generalized Branciari metric space and let $\{x_n\}$ be a convergent sequence in $X$. If the sequence $\{x_n\}$ is Cauchy, and $x_n \neq x_m$ for all $n, m \in \mathbb{N}$ with $m \neq n$, then the limit of $\{x_n\}$ is unique.

**Proof.** Suppose that $\{x_n\} \subseteq X$ is a sequence satisfying the conditions of Lemma 1, and suppose that

$$\lim_{n \to +\infty} d(x_n, x) = \lim_{n \to +\infty} d(x_n, y) = 0$$

for some $x, y \in X$. Because $x_n \neq x_m$ for all $n, m \in \mathbb{N}$ with $m \neq n$, there exists $p \in \mathbb{N}$ such that

$$x_n \in X \setminus \{x, y\} \quad \text{for all } n \geq p.$$

Then for $m > n \geq p$ we have:

$$\begin{aligned} d(x, y) &\leq d(x, x_n) + d(x_n, x_m) + d(x_m, y) \\ &\quad + d(x, x_m) + d(x_n, y) \to 0 \end{aligned}$$

as $n, m \to +\infty$. But this implies $d(x, y) = 0$, and hence $x = y$.

We introduce the next definition.

**Definition 10.** Let $X$ be a dislocated generalized Branciari metric space. A self-mapping $S : X \to X$ is called a contraction if there exists $\lambda \in [0, 1)$ such that for each $x, y \in X$,

$$d(Sx, Sy) \leq \lambda d(x, y). \tag{1}$$

In this section, we prove the Banach fixed point theorem in dislocated generalized Branciari metric spaces.

**Theorem 11.** Let $X$ be a complete dislocated generalized Branciari metric space and let $S$ be a contraction on $X$. Then $S$ has a unique fixed point.

**Proof.** Let $x \in X$ be an arbitrary point, and let $x_n = S^n x$ for all $n \in \mathbb{N}_0$. Then by the repeated use of the contractive condition (1) we get

$$d(x_n, x_{n+1}) \leq \lambda d(x_{n-1}, x_n) \leq \cdots \leq \lambda^n d(x_0, x_1)$$

for all $n \in \mathbb{N}_0$. Hence,

$$\lim_{n \to +\infty} d(x_n, x_{n+1}) = 0.$$

If $x_n = x_{n+1}$ for some $n \in \mathbb{N}_0$, then $x_n = Sx_n$, i.e. $x_n$ is a fixed point of the mapping $S$. Therefore, we can assume that $x_n \neq x_{n+1}$ for all $n \in \mathbb{N}_0$.

Then, without loss of generality, we can also suppose that $x_n \neq x_m$ for all $n, m \in \mathbb{N}_0$ with $m \neq n$. Indeed, let $x_n = x_m$ for some $n, m \in \mathbb{N}_0$ and let $m > n$. Then

$$0 < d(x_n, x_{n+1}) = d(x_m, x_{m+1}).$$

On the other hand, by (1) we have

$$0 < d(x_m, x_{m+1}) \leq \lambda d(x_{m-1}, x_m)$$

$$\leq \cdots \leq \lambda^{m-n} d(x_n, x_{n+1}) < d(x_n, x_{n+1}),$$

which is a contradiction.

Next, by two-step induction we will prove that

$$d(x_0, x_n) \leq c \sum_{k=0}^{n-1} F_{k+1} \lambda^k, \quad \text{for all } n \in \mathbb{N}, \tag{2}$$

where

$$c = d(x_0, x_1) + d(x_1, x_2) + d(x_0, x_2),$$

and $\{F_k\}_{k \in \mathbb{N}}$ is the Fibonacci sequence, defined recursively by

$$F_1 = F_2 = 1, \qquad F_n = F_{n-1} + F_{n-2}, \qquad n \geq 3.$$

For $n = 1$ and $n = 2$, the statement (2) holds trivially. Now, for an arbitrary $n \geq 3$, suppose that (2) is true for $n - 1$ and $n - 2$. Then we obtain

$$d(x_0, x_n) \leq d(x_0, x_1) + d(x_1, x_2) + d(x_2, x_n)$$

$$+ d(x_0, x_2) + d(x_1, x_n)$$

$$\leq d(x_0, x_1) + d(x_1, x_2) + d(x_0, x_2)$$

$$+ \lambda^2 d(x_0, x_{n-2}) + \lambda d(x_0, x_{n-1})$$

$$\leq c + c\lambda^2 \sum_{k=0}^{n-3} F_{k+1} \lambda^k + c\lambda \sum_{k=0}^{n-2} F_{k+1} \lambda^k$$

$$= c + c \sum_{k=0}^{n-3} F_{k+1} \lambda^{k+2} + c \sum_{k=0}^{n-2} F_{k+1} \lambda^{k+1}$$

$$= c + c\lambda + c \sum_{k=2}^{n-1} (F_{k-1} + F_k)\lambda^k$$

$$= c \sum_{k=0}^{n-1} F_{k+1} \lambda^k.$$

It is known that

$$\sum_{k=0}^{+\infty} F_{k+1} \lambda^k = 1/(1 - \lambda - \lambda^2), \qquad |\lambda| < \phi^{-1}, \tag{3}$$

where

$$\phi = (1 + \sqrt{5})/2$$

is the golden ratio constant (see e.g. [6]). Hence, to finally prove that the sequence $\{x_n\}$ is Cauchy, we distinguish two cases.

(1) $\lambda \in [0, \phi^{-1})$: Then by (1), (2) and (3), for all $m, n \in \mathbb{N}$ such that $m > n$, we have

$$d(x_n, x_m) \leq \lambda^n d(x_0, x_{m-n})$$

$$\leq c\lambda^n \sum_{k=0}^{m-n-1} F_{k+1} \lambda^k$$

$$\leq c\lambda^n \sum_{k=0}^{+\infty} F_{k+1} \lambda^k$$

$$= c\lambda^n/(1 - \lambda - \lambda^2) \to 0 \text{ as } m, n \to +\infty.$$

(2) $\lambda \in [\phi^{-1}, 1)$: There exists a suitably large $n_0 \in \mathbb{N}$ such that $\lambda^{n_0} < \phi^{-1}$. Then by (1) we have

$$d(S^{n_0}x, S^{n_0}y) \leq \lambda^{n_0} d(x, y)$$

for all $x, y \in X$. Therefore, this case is reduced to the previous one by applying the same procedure to the mapping $S^{n_0}$. Since $(X, d)$ is a complete d.g.B.m.s., there exists $a \in X$ such that

$$\lim_{n \to +\infty} d(x_n, a) = 0.$$

By Lemma 1 the limit $a$ is unique, as $\{x_n\}$ is a Cauchy sequence of pairwise distinct points. Then from $d(x_{n+1}, Sa) \leq \lambda d(x_n, a) \to 0$ as $n \to \infty$ we conclude that $Sa = a$, i.e. $a$ is a fixed point of the mapping $S$. Its uniqueness is easily shown by contradiction, using the contractive condition (1). □

We generalize Definition 10.

**Definition 12.** Let $X$ be a dislocated quasi-generalized Branciari metric space. A continuous self-mapping $S : X \to X$ is called a contraction if there exists $\lambda \in [0, 1)$ such that for each $x,y \in X$,

$$d(Sx, Sy) \leq \lambda d(x, y). \tag{4}$$

We obtain the following theorem which generalizes Theorem 11.

**Theorem 13.** Let $X$ be a complete dislocated quasi-generalized Branciari metric space and let $S$ be a contraction on $X$. Then $S$ has a unique fixed point.

**Proof.** The proof is similar to the proof of Theorem 11.

□

We have the following definition.

**Definition 14.** Let $X$ be a quasi-generalized Branciari metric space. A continuous self-mapping $S : X \to X$ is called a contraction if there exists $\lambda \in [0, 1)$ such that for each $x,y \in X$,

$$d(Sx, Sy) \leq \lambda d(x, y). \tag{5}$$

We finish with the following theorem.

**Theorem 15.** Let $X$ be a complete quasi-generalized Branciari metric space and let $S$ be a contraction on $X$. Then $S$ has a unique fixed point.

**Proof.** The proof is similar to the proof of Theorem 11.

## 3 CONCLUSIONS

In this paper, we introduce the notions of dislocated generalized Branciari metric spaces, dislocated quasi-generalized Branciari metric spaces and quasi-generalized Branciari metric spaces. In particular, we establish a Banach-type fixed point theorem in complete dislocated generalized Branciari metric spaces. The proof is based on an iterative approach and a two-step induction argument involving the Fibonacci sequence. Furthermore, we extend the obtained result to complete dislocated quasi-generalized Branciari metric spaces and complete quasi-generalized Branciari metric spaces under an appropriate continuity assumption. These results contribute to the development of fixed point theory in generalized metric structures.